\documentclass[preprint,12pt,number,a4paper]{elsarticle}
\usepackage[T1]{fontenc}
\usepackage{lmodern}
\usepackage{amsmath,amssymb,amsthm,mathtools}
\usepackage{booktabs,array}
\usepackage{tikz}
\tikzset{vertex/.style={circle,inner sep=0pt,minimum size=4.5pt,fill=black},
         cycleedge/.style={line width=1.05pt}}
\usepackage{microtype}
\usepackage[hidelinks]{hyperref}
\hypersetup{pdftitle={Spectral Determination of Cycles and Small Subgraphs in Complete Truncations},pdfauthor={Yueying Meng, Hong Bian, Yuqing Lin}}

\newtheorem{theorem}{Theorem}
\newtheorem{problem}{Problem}
\newtheorem{lemma}{Lemma}[section]
\newtheorem{proposition}[lemma]{Proposition}
\newtheorem{corollary}[lemma]{Corollary}
\theoremstyle{remark}
\newtheorem{remark}[lemma]{Remark}
\newcommand{\spec}{\operatorname{Spec}}
\newcommand{\tr}{\operatorname{tr}}

\newcommand{\Pcal}{\mathcal P}
\newcommand{\Lcal}{\mathcal L}
\newcommand{\af}{A_f}

\journal{Linear Algebra and its Applications}

\begin{document}
\begin{frontmatter}

\title{Spectral Determination of Cycles and Small Subgraphs in Complete Truncations}

\author[xjnu]{Yueying Meng}
\author[xjnu]{Hong Bian\corref{cor1}}
\ead{bh1218@163.com}
\author[uon]{Yuqing Lin}
\cortext[cor1]{Corresponding author.}

\affiliation[xjnu]{organization={School of Mathematical Sciences, Xinjiang Normal University},
                   city={Urumqi},
                   country={China}}
\affiliation[uon]{organization={School of Computer and Information Sciences, The~University~of~Newcastle},
                  city={Callaghan},
                  state={NSW},
                  country={Australia}}

\begin{abstract}
Which cycles and small subgraphs of a graph $G$ can be counted from the weighted spectra of its complete truncation $T(G)$? We allow all positive symmetric edge weights that depend only on endpoint degrees. Two connected graphs on eleven vertices are cospectral for every such weight, yet the weighted spectra of their truncations distinguish them. For finite simple graphs without isolated vertices, we prove that the weighted spectra of $T(G)$ determine the number of $k$-cycles in $G$ if and only if $3\leq k\leq5$. For a connected graph $F$ on at most four vertices, they determine the number of copies of $F$ if and only if $F$ is a tree or a unicyclic graph. In both classifications, five moment polynomials recover every degree-labelled count in the positive cases. At any length, one moment coefficient suffices for each cyclic pattern of pairwise distinct degrees. We construct connected counterexamples for every $k\geq6$, including an irregular pair with different counts for two nonconstant six-cycle patterns.
\end{abstract}


\end{frontmatter}

\section{Introduction}
Suppose that each device in a network has one port for every incident link, and that a signal can pass between any two ports of the same device. Three ports on one device form a triangle. A route around three mutually adjacent devices, however, uses three links and three transfers. In the graph on the ports it forms a six-cycle. Can we tell how many triangles the original network contains from the spectra of the graph on its ports?

This model arises in the study of inflated networks, including optical routing \cite{togni} and strong edge colouring \cite{vikram}. We ask which features of the original network the graph on its ports reveals.

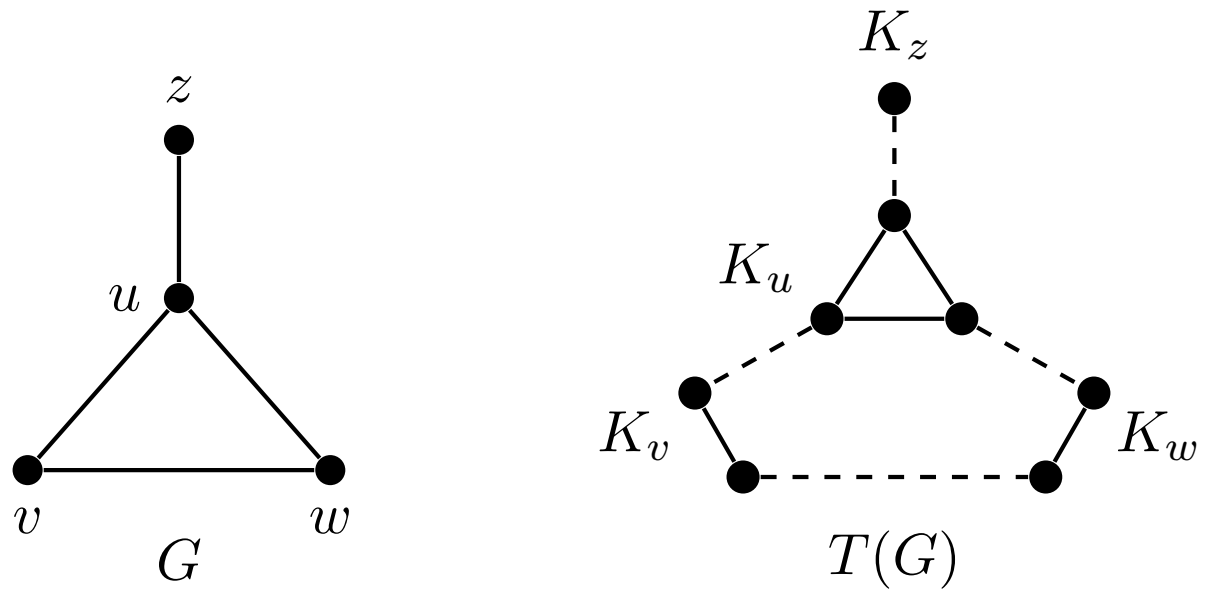
\begin{figure}[htbp]
\centering
\begin{tikzpicture}[scale=.91, every node/.style={font=\small},
vrt/.style={circle,inner sep=2pt,fill=black}, port/.style={circle,inner sep=2.2pt,fill=black}]
\node[vrt,label=above:$z$] (z) at (0,2.4){};
\node[vrt,label=left:$u$] (u) at (0,1.25){};
\node[vrt,label=below:$v$] (v) at (-1.1,0){};
\node[vrt,label=below:$w$] (w) at (1.1,0){};
\draw[thick] (z)--(u)--(v)--(w)--(u);
\node at (0,-.65){$G$};
\begin{scope}[xshift=5.2cm]
\node[port,label=above:$K_z$] (zz) at (0,2.7){};
\node[port] (uz) at (0,1.85){};
\node[port] (uv) at (-.49,1.1){};
\node[port] (uw) at (.49,1.1){};
\draw[thick] (uz)--(uv)--(uw)--(uz);
\node[left] at (-.56,1.47){$K_u$};
\node[port] (vu) at (-1.45,.56){};
\node[port] (vw) at (-1.1,-.05){};
\draw[thick] (vu)--(vw);
\node[left] at (-1.45,.25){$K_v$};
\node[port] (wu) at (1.45,.56){};
\node[port] (wv) at (1.1,-.05){};
\draw[thick] (wu)--(wv);
\node[right] at (1.45,.25){$K_w$};
\draw[dashed,thick] (zz)--(uz) (uv)--(vu) (uw)--(wu) (vw)--(wv);
\node at (0,-.65){$T(G)$};
\end{scope}
\end{tikzpicture}
\caption{A triangle with a pendant edge and its complete truncation. The triangle lifts to an alternating six-cycle. Solid edges on the right are internal, and dashed edges are external.}
\label{fig:lift}
\end{figure}

Let $G$ be a finite simple graph without isolated vertices. Its \emph{complete truncation} $T(G)$ has the incidences $(v,e)$ of $G$ as vertices. The incidences at $v$ induce a clique $K_v$ of order $d_G(v)$, whose edges are called \emph{internal}. Each edge $e=uv$ gives an \emph{external} edge joining $(u,e)$ to $(v,e)$. The external edges form a perfect matching. Figure~\ref{fig:lift} illustrates a triangle with a pendant edge and its complete truncation.

Complete truncation is a special case of generalized truncation \cite{alspach}. Equivalently, $T(G)=L(S(G))$, where $S(G)$ subdivides every edge once.

\subsection{What does truncation reveal?}

For a positive symmetric function $f$ on pairs of positive integers, give each edge $uv$ of a graph $X$ weight $f(d_X(u),d_X(v))$. Write $\af(X)$ for the resulting weighted adjacency matrix. Li and Yang \cite{liyang-unified,liyang} studied interlacing, extremal eigenvalues and energy for these matrices. We call two graphs \emph{universally degree-weighted cospectral} if their matrices $\af$ have the same spectrum, with multiplicities, for every common choice of $f$.

Each incidence $(v,e)$ has $d_G(v)-1$ internal neighbours and one external neighbour. Thus
\begin{equation}\label{eq:degree}
d_{T(G)}((v,e))=d_G(v).
\end{equation}
Since both graphs use the same degree labels, what can the weighted spectra of $T(G)$ tell us that those of $G$ cannot?

Proposition~\ref{prop:eleven} gives a concrete answer. Two connected graphs on eleven vertices have identical weighted spectra for every $f$. In one graph a vertex of degree three has three neighbours of degree two. In the other, no such vertex exists. The ninth moment of the weighted truncation distinguishes the graphs when $f(3,3)=2$ and all other weights are one. To see how the three neighbours enter this moment, follow the triangle of incidences at the central vertex. At each corner, cross the external edge and return. The three internal steps and six external steps give a closed walk of length nine.

For regular graphs the situation is different. If $G$ is $r$-regular, then $\af(T(G))=f(r,r)A(T(G))$. This operation is also called clique insertion \cite{zhang2013}. For $r\geq3$, Zhang et al.~\cite{zhang2009} proved that an $r$-regular graph of order $n$ and size $m$ satisfies
\begin{equation}\label{eq:regular}
\phi_{T(G)}(t)=[t(t+2)]^{m-n}\phi_G\bigl(t^2-(r-2)t-r\bigr),
\end{equation}
where $\phi_G(t)=\det(tI-A(G))$. For fixed $r$, the order $2m$ of $T(G)$ determines $n$. Hence the two ordinary spectra determine each other.

\subsection{From spectral moments to subgraph counts}

Minchenko and Wanless \cite{minchenko} express the spectral moments of regular graphs as linear combinations of subgraph counts. Recovering an individual count requires separating the terms in such a combination. For example, if $t_v$ is the number of triangles through $v$, the fifth-moment identity of Preciado and Jadbabaie \cite{preciado} gives
\[
\tr A(G)^5=10c_5(G)+10\sum_{v\in V(G)}(d_G(v)-1)t_v.
\]
For an $r$-regular graph the sum is $3(r-1)c_3(G)$, so the third and fifth moments determine $c_5(G)$. For irregular graphs the correction depends on the degrees of the vertices on each triangle.

Dehghan and Banihashemi \cite{dehghan-positive,dehghan} studied recovery from the adjacency spectrum and degree sequences of bipartite graphs. For biregular graphs of girth $g$, these data determine the number of cycles of each even length from $g$ to $2g-2$. Their switching examples show that recovery can fail at length $2g$.

Here we vary the weights on $T(G)$ independently by degree pair and ask which cyclic orders of degrees can be counted in $G$, including those with repeated degrees.

\subsection{The recovery problem}

The \emph{joint degree data} comprise vertex counts $n_a$ by degree and edge counts $e_{ab}=e_{ba}$ by endpoint degrees. We count each edge once. We use the second moment to invert the one-step formula of Ponciano et al.~\cite[Theorem~1]{ponciano} for subdivided-line graphs.

Write $N_F(G)$ for the number of copies of $F$ in $G$. Copies need not be induced. A \emph{degree-labelled copy} records the degree in $G$ of each vertex of $F$. We identify assignments that differ by an automorphism of $F$ and write $N_F(G;\mathbf a)$ for the count with assignment $\mathbf a$.

Write $c_k(G)$ for the number of $k$-cycles, counted by edge set with chords allowed. We write $c_k(G;\pi)$ for the count with cyclic degree pattern $\pi=(a_1,\ldots,a_k)$, abbreviated $a_1\cdots a_k$, up to rotation and reversal. The triangle in Figure~\ref{fig:lift} has pattern $(3,2,2)$.

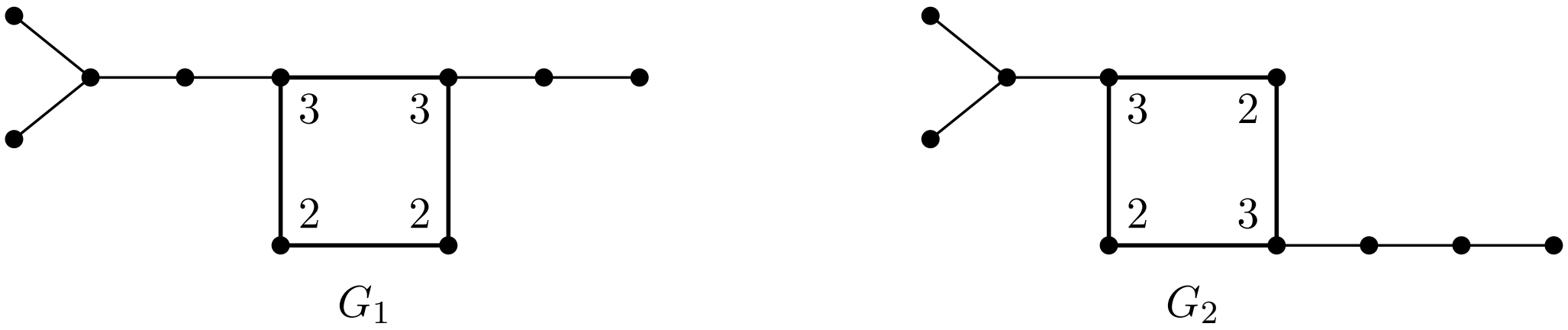
\begin{figure}[!htbp]
\centering
\begin{tikzpicture}[x=.92cm,y=.92cm,line width=.65pt,line join=round,font=\small]
\foreach \j/\shift in {1/0,2/7.8}{
 \begin{scope}[shift={(\shift,0)}]
 \coordinate (u) at (-.79,.79);
 \coordinate (v) at (.79,.79);
 \coordinate (w) at (.79,-.79);
 \coordinate (z) at (-.79,-.79);
 \draw[cycleedge] (u)--(v)--(w)--(z)--cycle;
 \ifnum\j=1
   \coordinate (t) at (-2.58,.79);
   \coordinate (x) at (-1.69,.79);
   \coordinate (y) at (1.69,.79);
   \coordinate (l) at (2.59,.79);
   \draw (u)--(x)--(t) (v)--(y)--(l);
   \node[below left,inner sep=4pt] at (v) {$3$};
   \node[above left,inner sep=4pt] at (w) {$2$};
 \else
   \coordinate (t) at (-1.75,.79);
   \coordinate (x) at (1.66,-.79);
   \coordinate (y) at (2.53,-.79);
   \coordinate (l) at (3.40,-.79);
   \draw (u)--(t) (w)--(x)--(y)--(l);
   \node[below left,inner sep=4pt] at (v) {$2$};
   \node[above left,inner sep=4pt] at (w) {$3$};
 \fi
 \coordinate (p) at ([shift={(-.72,.58)}]t);
 \coordinate (q) at ([shift={(-.72,-.58)}]t);
 \draw (p)--(t)--(q);
 \node[below right,inner sep=4pt] at (u) {$3$};
 \node[above right,inner sep=4pt] at (z) {$2$};
 \foreach \pt in {u,v,w,z,t,x,y,l,p,q} \node[vertex] at (\pt) {};
 \node at (0,-1.35) {$G_{\j}$};
 \end{scope}
}
\end{tikzpicture}
\caption{Two unicyclic graphs with the same joint degree data.}\label{fig:pair}
\end{figure}

In Figure~\ref{fig:pair} the degree-three vertices on the unique cycle are adjacent in $G_1$ and opposite in $G_2$. Can the weighted spectra of the truncations detect this difference?

Even when the spectra do not identify the graph up to isomorphism \cite{vandam,wangzhao}, they may determine individual subgraph counts.

\begin{problem}\label{prob:main}
For which graphs $F$ do the degree-based weighted spectra of $T(G)$ determine $N_F(G)$? When do they also determine the count for every degree assignment on $F$?
\end{problem}

\subsection{Main results}
We consider all finite simple hosts $G$ without isolated vertices.

\begin{theorem}\label{thm:classification}
For a fixed integer $k\geq3$, the following statements are equivalent.
\begin{enumerate}
\setlength{\itemsep}{1pt}
\item The weighted spectra of $T(G)$ determine $c_k(G;\pi)$ for every cyclic degree pattern $\pi$.
\item These spectra determine the total number $c_k(G)$ of $k$-cycles.
\item $3\leq k\leq5$.
\end{enumerate}
\end{theorem}

\begin{theorem}\label{thm:small}
Let $F$ be a connected simple graph on at most four vertices. The following statements are equivalent.
\begin{enumerate}
\setlength{\itemsep}{1pt}
\item The weighted spectra of $T(G)$ determine $N_F(G;\mathbf a)$ for every degree assignment $\mathbf a$.
\item These spectra determine $N_F(G)$.
\item $|E(F)|\leq |V(F)|$, that is, $F$ is a tree or a unicyclic graph.
\end{enumerate}
\end{theorem}

Both theorems remain true when the host graph $G$ is required to be connected. Among the connected graphs on four vertices, the only exceptions to recovery are the diamond $K_4-e$ and the complete graph $K_4$.

Let $P_j$ and $C_j$ denote the path and cycle on $j$ vertices. Write $D$ for a triangle with one pendant edge. The moment polynomial $W_r$ is the trace of the $r$th power of the weighted adjacency matrix of $T(G)$, with one variable for each unordered degree pair.

\begin{theorem}\label{thm:main}
The five polynomials $W_2,W_6,W_8,W_9,W_{10}$ determine the joint degree data of $G$ and all degree-labelled counts of
\[
P_3,\quad P_4,\quad K_{1,3},\quad D,\quad C_3,\quad C_4,\quad C_5.
\]
\end{theorem}

In particular, for each degree $a\leq3$, we recover the distribution of the multiset of neighbour degrees (Corollary~\ref{cor:profiles}). The next theorem shows that even for long cycles, some individual counts are determined.

\begin{theorem}\label{thm:distinct}
Let $k\geq3$. For every pattern $\pi$ of $k$ pairwise distinct degrees, a single coefficient of $W_{2k}$ determines $c_k(G;\pi)$.
\end{theorem}

To prove Theorem~\ref{thm:main}, we group closed walks in $T(G)$ by the edges of $G$ whose external copies they traverse. Different groups can contribute to the same monomial. At order ten, for instance, walks supported on a four-vertex path and on a five-cycle can have identical weights. Counting extensions of shorter paths separates these contributions.

A pair of $4$-regular graphs on twelve vertices gives two obstructions. The graphs have $49$ and $46$ six-cycles, and $7$ and $6$ diamonds, respectively. Adding a path alongside each edge extends the cycle obstruction to arbitrary lengths. Adding just one vertex instead gives an irregular pair in which the two degree patterns in Figure~\ref{fig:collision} both have different counts. Section~\ref{sec:distinct} gives both cycle constructions. Section~\ref{sec:examples} completes the small-subgraph classification and examines when truncation preserves cospectrality.

\section{Moment polynomials and closed walks}\label{sec:prelim}
Write $\mathcal D(G)$ for the set of degrees in $G$. Introduce a variable $x_{ab}=x_{ba}$ for each unordered pair of degrees, allowing $a=b$. An internal edge in a clique of order $a$ has weight $x_{aa}$. An external edge corresponding to an $ab$-edge of $G$ has weight $x_{ab}$. These weights coincide when $a=b$.

Let $A(\mathbf x)$ be the resulting weighted adjacency matrix of $T(G)$. For $r\geq1$ define
\[
W_r=W_r(G;\mathbf x)=\tr A(\mathbf x)^r.
\]
For a monomial $M$, $[M]W_r$ denotes its coefficient in $W_r$. By matrix multiplication it counts rooted closed walks $(u_0,u_1,\ldots,u_{r-1},u_0)$ of weight $M$. The weight is the product of edge weights with multiplicity, and each ordered vertex sequence is counted once.

\begin{lemma}\label{lem:moments}
Universally degree-weighted cospectral truncations have identical moment polynomials at every order. Conversely, if $G$ and $H$ each have $m$ edges, equality of the first $2m$ moment polynomials suffices for universal degree-weighted cospectrality of their truncations.
\end{lemma}
\begin{proof}
Use the variables indexed by $\mathcal D(G)\cup\mathcal D(H)$. Every positive assignment extends to a positive symmetric weight function. Equal spectra give equal power sums, so the difference of the two moment polynomials vanishes on the positive orthant and is identically zero. Conversely, Newton's identities recover the characteristic polynomial of a matrix of order $2m$ from its first $2m$ power sums.
\end{proof}

\subsection{Alternating lifts and degree patterns}

Let $\Pcal_k$ be the set of degree patterns of $k$-cycles over the degrees under consideration, using one representative up to cyclic shifts and reversal. Only degrees at least two occur on a cycle. For $\pi=(a_1,\ldots,a_k)\in\Pcal_k$ put
\begin{equation}\label{eq:liftmonomial}
M_\pi=\prod_{i=1}^k x_{a_i a_i}x_{a_i a_{i+1}},\qquad a_{k+1}=a_1.
\end{equation}

\begin{lemma}\label{lem:lift}
Each copy of $C_k$ in $G$ with pattern $\pi$ lifts to an alternating $2k$-cycle in $T(G)$. The rooted walks going once around the lift contribute $4kM_\pi$ to $W_{2k}$.
\end{lemma}
\begin{proof}
Let $e_i=v_iv_{i+1}$ be its edges in cyclic order. At $v_i$, move from $(v_i,e_{i-1})$ to $(v_i,e_i)$. Then traverse the external edge corresponding to $e_i$. These steps give a cycle on $2k$ distinct incidences with weight $M_\pi$. There are $2k$ starting incidences and two directions. Repeated degrees do not identify any of the resulting walks.
\end{proof}

Even after isolating alternating lifts, one must distinguish their degree patterns. For a monomial $M$, denote by $\lambda_i(M)$ the exponent of $y_i$ under the substitution
\[
\left.M\right|_{x_{ij}=y_iy_j}=\prod_i y_i^{\lambda_i(M)}.
\]
A factor $x_{ii}$ contributes twice to $\lambda_i$. The original monomial is retained to determine adjacency of the degrees.

\begin{lemma}\label{lem:injective}
For $3\leq k\leq5$, the monomial $M_\pi$ determines $\pi\in\Pcal_k$ up to cyclic shifts and reversal.
\end{lemma}
\begin{proof}
Let $m_i$ be the multiplicity of $i$ in $\pi$. Each occurrence contributes four to $\lambda_i(M_\pi)$, so $m_i=\lambda_i(M_\pi)/4$. Dividing by $\prod_i x_{ii}^{m_i}$ gives the multiset of consecutive unordered pairs. If all degrees are distinct, these pairs give the cycle on the degree labels. A constant pattern is also immediate.

With two distinct labels, choose a label of minimum multiplicity. It occurs once or twice. In the latter case its two occurrences are at distance one or two, according as the corresponding equal pair is present or absent. With three distinct labels and only one repeated label, the singleton labels are either adjacent or at distance two, determining the pattern. The remaining case with three labels has multiplicities $2,2,1$. Start just after the unique occurrence of $c$. Up to reversal the four remaining labels are one of
\[
aabb,\quad abba,\quad baab,\quad abab.
\]
The presence or absence of the pairs $aa$ and $bb$ distinguishes the four cases.

Finally, with four distinct labels, one occurs twice and $k=5$. If the two occurrences of $a$ are adjacent, contracting their common edge gives a cycle on four distinct labels. Otherwise the pattern has the form $abacd$. The factor $x_{ab}^2$ in the external-pair product identifies the label between the two occurrences of $a$ on the shorter arc. Interchanging $c$ and $d$ reverses the cyclic order.
\end{proof}

\subsection{External supports}

The \emph{external support} of a walk in $T(G)$ is the subgraph of $G$ formed by the edges whose external copies are traversed. If it is nonempty, contracting each replacement clique and omitting internal steps gives a walk in $G$. Thus a closed walk projects to a closed walk with connected external support. Changing from one external edge to another requires at least one internal step.

\begin{lemma}\label{lem:support10}
The possible nonempty external supports through length ten are listed below, grouped by the minimum walk length for each support.
\[
\begin{array}{c|ccccc}
\text{Length}&2&6&8&9&10\\ \hline
\text{Support}&K_2&P_3, C_3&C_4&K_{1,3}, D&P_4,C_5
\end{array}
\]
For $3\leq k\leq5$, a walk of length $2k$ with support $C_k$ goes once around the alternating lift.
\end{lemma}
\begin{proof}
A single edge requires two crossings. Otherwise, let $m\geq2$ be the number of distinct external edges and $s$ the number of external steps. In the cyclic sequence of external steps, group consecutive occurrences of the same edge into maximal runs. Each of the at least $m$ changes between runs requires an internal step. Thus a walk of length $r$ satisfies
\begin{equation}\label{eq:bound}
r\geq s+m\geq 2m.
\end{equation}
If $r=2m$, every external edge is used once, with one internal step between consecutive crossings. The support is Eulerian. For $m\leq5$ its decomposition into simple cycles has only one member, since each cycle has at least three edges. This proves the assertion about alternating lifts and handles $m=5$.

Every bridge is crossed at least twice. A tree therefore requires $r\geq3m$, so $m\leq3$. The two edges of $P_3$ require two changes at the centre. The three edges of $K_{1,3}$ require three changes there. In $P_4$ each internal vertex requires at least two changes, giving six crossings and four internal steps. Traversing each edge once in each direction and changing incidences in one step attains these bounds.

The remaining cyclic supports with at most four edges are $C_3,C_4$ and $D$. In $D$, crossing the pendant edge twice and going around the triangle once gives the minimum of five crossings and four changes.
\end{proof}

\subsection{Contribution of a fixed support}

We next count the possible internal passages through a replacement clique. Let $V_a=J_a-I_a$ be the adjacency matrix of $K_a$. Write $R_a(\ell)$ for the number of walks of length $\ell$ from a fixed vertex back to itself, and $L_a(\ell)$ for walks between two fixed distinct vertices (the latter used only for $a\geq2$). The eigenvalues of $V_a$ are $a-1$ on the constant subspace and $-1$ on its orthogonal complement. Thus, for $\ell\geq1$,
\[
V_a^\ell=(a-1)^\ell J_a/a+(-1)^\ell(I_a-J_a/a).
\]
Its diagonal and off-diagonal entries give
\begin{equation}\label{eq:RL}
R_a(\ell)=\frac{(a-1)^\ell+(a-1)(-1)^\ell}{a},\qquad
L_a(\ell)=\frac{(a-1)^\ell-(-1)^\ell}{a}.
\end{equation}
At $\ell=0$ take $R_a(0)=1$ and $L_a(0)=0$. In particular,
\begin{align*}
R_a(1)&=0,&R_a(2)&=a-1,&R_a(3)&=(a-1)(a-2),\\
L_a(1)&=1,&L_a(2)&=a-2,&L_a(3)&=a^2-3a+3.
\end{align*}
An internal passage of length $\ell$ in a replacement clique of order $a$ contributes weight $x_{aa}^{\ell}$.
To count all rooted walks, start with those beginning with an external step. For fixed length $r$ and $s>0$ external steps, the factor converting this count to the number of all rooted walks is
\begin{equation}\label{eq:root}
r/s.
\end{equation}
Indeed, mark one of the $s$ external positions of a rooted walk and rotate the sequence so that the marked step comes first. Each resulting walk has $r$ preimages distinguished by the position of the mark. This also covers periodic walks.
\begin{lemma}\label{lem:contribution}
For each $r$, the contribution of a fixed nonempty external support $F$ to $W_r$ depends only on $F$ and its degree labels $\mathbf a$ in $G$.
\end{lemma}
\begin{proof}

Fix a connected subgraph $F$ of $G$ with at least one edge, put $a_v=d_G(v)$ for $v\in V(F)$ and $\mathbf a=(a_v)_{v\in V(F)}$. Let $\mathcal W_s(F)$ be the set of all ordered closed walks $w=(v_0,v_1,\ldots,v_{s-1},v_0)$ in $F$ using every edge of $F$. Put $e_j=v_jv_{j+1}$ with indices read modulo $s$. Define
\[
Q_a(\ell;e,e')=\begin{cases}R_a(\ell),&e=e',\\L_a(\ell),&e\ne e'.\end{cases}
\]
The walks with external support exactly $F$ contribute
\begin{equation}\label{eq:Phi}
\begin{aligned}
\Phi_r(F;\mathbf a)
={}&\sum_{s=1}^r\frac rs\sum_{w\in\mathcal W_s(F)}
  \left(\prod_{j=0}^{s-1}x_{a_{v_j}a_{v_{j+1}}}\right)\\
&\quad\times
\sum_{\substack{\ell_0+\cdots+\ell_{s-1}=r-s\\\ell_j\geq0}}
\prod_{j=0}^{s-1} Q_{a_{v_j}}(\ell_j;e_{j-1},e_j)x_{a_{v_j}a_{v_j}}^{\ell_j}.
\end{aligned}
\end{equation}
Indeed, the projected walk $w$ fixes the external steps. At $v_j$, the passage of length $\ell_j$ joins the incidences of $e_{j-1}$ and $e_j$. These choices are independent. They may use incidences of edges outside $F$, but may not traverse the corresponding external edges, so their numbers depend only on $F$ and the prescribed degrees. The change of root in \eqref{eq:root} supplies the factor $r/s$.
\end{proof}

Write $U_r(F)$ for the total contribution of copies of $F$, and $U_r(\varnothing)$ for that of walks confined to one clique. Then
\begin{align}
U_r(F)&=\sum_{\mathbf a} N_F(G;\mathbf a)\Phi_r(F;\mathbf a),\label{eq:known}\\
U_r(\varnothing)&=\sum_a n_a\bigl((a-1)^r+(a-1)(-1)^r\bigr)x_{aa}^r.\notag
\end{align}
The first sum uses one representative of each admissible assignment up to automorphisms of $F$. Once we know the labelled counts of $F$, we can subtract its contribution at every subsequent order.

\section{Joint degree data, two-edge paths and triangles}\label{sec:triangles}
At order six, paths and triangles occur for the first time. We recover the paths first because a path and a triangle with all degrees equal contribute to the same coefficient.

\begin{proposition}\label{prop:joint}
The second moment polynomial $W_2$ determines $n_a$ and $e_{ab}$ for all positive integers $a,b$.
\end{proposition}
\begin{proof}
Each edge of $T(G)$ gives two rooted closed walks of length two. A replacement clique of order $a$ contributes $\binom a2$ internal edges, and each $ab$-edge of $G$ gives one external edge. Thus
\begin{equation}\label{eq:w2}
W_2=2\sum_a\left(\binom a2 n_a+e_{aa}\right)x_{aa}^2
+2\sum_{a<b}e_{ab}x_{ab}^2.
\end{equation}
For $a\ne b$, $e_{ab}=\tfrac12[x_{ab}^2]W_2$. Define
\[
B_a=[x_{aa}^{2}]W_2,\qquad D_a=\sum_{b\ne a}e_{ab}.
\]
Since $an_a=2e_{aa}+D_a$, Equation~\eqref{eq:w2} gives
\[
B_a=a(a-1)n_a+2e_{aa}=a^2n_a-D_a.
\]
Consequently
\begin{equation}\label{eq:joint-recovery}
 {n_a=\frac{B_a+D_a}{a^2},\qquad
e_{aa}=\frac{an_a-D_a}{2}.}
\end{equation}
These formulas apply to all positive degrees, including $a=1$ and $a=2$.
\end{proof}

Let $N_{a;bc}=N_{a;cb}$ denote the number of copies of $P_3$ whose middle vertex has degree $a$ and whose ends have degrees $b,c$. The ends are distinct and unordered, and they may be adjacent in $G$.

\begin{lemma}\label{lem:paths2}
The polynomials $W_2,W_6$ determine every $N_{a;bc}$. For $a\ne b$,
\begin{equation}\label{eq:pathbb}
[x_{aa}^2x_{ab}^4]W_6=6\bigl((a-1)e_{ab}+N_{a;bb}\bigr).
\end{equation}
For pairwise distinct $a,b,c$,
\begin{equation}\label{eq:pathbc}
[x_{aa}^2x_{ab}^2x_{ac}^2]W_6=6N_{a;bc}.
\end{equation}
\end{lemma}
\begin{proof}
A step of weight $x_{ab}$ with $a\ne b$ is external. Both monomials prescribe at least four external steps. By Lemma~\ref{lem:support10}, the support is a single edge or a path of length two (a triangle lift uses exactly three external steps).

For Equation~\eqref{eq:pathbb}, first fix one external $ab$-edge. Four crossings leave a return of length two at its $a$-end. There are two initial directions and two visits at which the return can occur. By \eqref{eq:root} this gives
\[
\frac64\cdot2\cdot2\cdot R_a(2)=6(a-1)
\]
walks per edge. For support $P_3$, each edge is traversed twice, and both internal steps join distinct incidences at the middle vertex. Their weight forces the middle vertex to have degree $a$. There are four projected walks starting with an external step. The factor $6/4$ gives six rooted walks per such path. This proves Equation~\eqref{eq:pathbb}. For Equation~\eqref{eq:pathbc}, the two different cross-degree weights force a path with end degrees $b,c$. The same count applies.

It remains to allow an end of degree $a$. Fix an $ab$-edge with $b\ne a$ and choose a second edge at its $a$-end. Each path with both ends of degree $b$ is counted twice. Thus
\begin{equation}\label{eq:pathab}
N_{a;ab}=(a-1)e_{ab}-2N_{a;bb}-\sum_{c\notin\{a,b\}}N_{a;bc}.
\end{equation}
Counting all unordered pairs of incident edges at every degree-$a$ vertex then gives
\[
N_{a;aa}=\binom a2 n_a-\sum_{\substack{b\leq c\\(b,c)\ne(a,a)}}N_{a;bc}.
\]
All quantities on the right are known.
\end{proof}

Let $t_{abc}=c_3(G;(a,b,c))$.

\begin{proposition}\label{prop:triangles}
The polynomials $W_2,W_6$ determine $t_{abc}$ for every degree pattern.
\end{proposition}
\begin{proof}
By Lemma~\ref{lem:support10}, removing walks whose external supports have at most two edges leaves only alternating triangle lifts. Set
\[
\widehat W_6=W_6-U_6(\varnothing)-U_6(K_2)-U_6(P_3).
\]
Proposition~\ref{prop:joint}, Lemma~\ref{lem:paths2} and \eqref{eq:known} determine all three subtractions. Lemmas~\ref{lem:lift} and~\ref{lem:injective} now give
\[
t_{abc}=\tfrac1{12}[M_{abc}]\widehat W_6.
\]
\end{proof}

For example, consider the constant pattern $aaa$. Put $s(a)=(a-1)^6+(a-1)$ and $p(a)=12a^3-42a^2+72a-40$. The subtraction above becomes
\begin{equation}\label{eq:taaa}
[x_{aa}^6]W_6=s(a)n_a+p(a)e_{aa}+6N_{a;aa}+12t_{aaa}.
\end{equation}
Walks with empty support in one clique contribute $\tr V_a^6=s(a)$. For a fixed external $aa$-edge the number of crossings belongs to $\{2,4,6\}$. With two crossings the two return lengths sum to four. With four crossings there is one return of length two. Six crossings leave no internal step. Counting both initial directions and using \eqref{eq:root} gives
\[
6\bigl(2R_a(4)+R_a(2)^2\bigr)+12R_a(2)+2=p(a).
\]
The remaining terms count the six rooted walks per two-edge path and the twelve rooted walks per triangle.

\section{Degree-labelled four-cycles}\label{sec:four}
Let $q_{abcd}=c_4(G;(a,b,c,d))$. For example, the two patterns $aabb$ and $abab$ have the same multiset of degrees but, when $a\ne b$, their lifts have different weights,
\[
M_{aabb}=x_{aa}^3x_{bb}^3x_{ab}^2,\qquad
M_{abab}=x_{aa}^2x_{bb}^2x_{ab}^4.
\]
\begin{proposition}\label{prop:four}
The polynomials $W_2,W_6,W_8$ determine $q_{abcd}$ for every degree pattern.
\end{proposition}
\begin{proof}
Put
\[
\widehat W_8=W_8-U_8(\varnothing)-U_8(K_2)-U_8(P_3)-U_8(C_3).
\]
Section~\ref{sec:triangles} gives the labelled counts needed for each subtraction in \eqref{eq:known}. By Lemma~\ref{lem:support10}, every remaining walk goes once around the alternating lift of a four-cycle. Writing $q_\pi=c_4(G;\pi)$, we obtain
\[
\widehat W_8=16\sum_{\pi\in\Pcal_4}q_\pi M_\pi,\qquad
q_\pi=\tfrac1{16}[M_\pi]\widehat W_8.
\]
The second equality follows from Lemma~\ref{lem:injective} even when all four labels agree.
\end{proof}

\medskip\noindent\textit{Why the subtraction matters.}
Consider the alternating degree pattern $abab$, where $a\ne b$. Its monomial $x_{aa}^2x_{bb}^2x_{ab}^4$ also occurs on a two-edge path of pattern $bab$. To see this, traverse each edge of the path out and back from the centre. The two changes of edge use one internal step each in the central clique. At one of the two ends, make a two-step return within its clique before coming back. This gives the same weight as a tour of the lifted four-cycle.

For a fixed path there are four choices of first external step, two choices of the end at which to make the return, and $b-1$ choices for its intermediate incidence. The change of root contributes a factor $8/4$. Thus these walks alone contribute
\[
\tfrac84\cdot4\cdot2(b-1)\,N_{a;bb}=16(b-1)N_{a;bb}
\]
to the coefficient in $W_8$. When $b=2$, each such path contributes as much as one four-cycle. Lemma~\ref{lem:paths2} supplies the path count needed to remove this contribution.

\medskip\noindent\textit{Returning to Figure~\ref{fig:pair}.}
The two unicyclic graphs have the same joint degree data
\[
(n_1,n_2,n_3)=(3,4,3),\qquad
(e_{12},e_{13},e_{22},e_{23},e_{33})=(1,2,1,5,1).
\]
Their unique cycles have patterns $(3,3,2,2)$ and $(3,2,3,2)$, respectively. Thus the coefficient of $x_{33}^3x_{22}^3x_{23}^2$ in $\widehat W_8$ is $16$ for $G_1$ and zero for $G_2$.

\section{Recovery at orders nine and ten}\label{sec:five}
At each of these orders two new supports appear together. We separate their contributions by extending copies of $P_3$ at the middle vertex for stars and at an end for paths.

For $r\in\{9,10\}$, let
\begin{equation}\label{eq:Br}
B_r=U_r(\varnothing)+U_r(K_2)+U_r(P_3)+U_r(C_3)+U_r(C_4).
\end{equation}
All terms are known by \eqref{eq:known} and Sections~\ref{sec:triangles}--\ref{sec:four}.

\subsection{Recovery of all three-stars and pendant triangles}
Let $\sigma_{a;bcd}$ count copies of $K_{1,3}$ with centre degree $a$ and leaf degrees $b,c,d$ in any order. Let $\rho_{a;bc;d}$ count copies of $D$ with attachment vertex of degree $a$, pendant vertex of degree $d$, and other triangle vertices of degrees $b,c$ in either order. The weights of shortest walks with these external supports are
\[
S_{a;bcd}=x_{aa}^3x_{ab}^2x_{ac}^2x_{ad}^2,\qquad
D_{a;bc;d}=x_{aa}^2x_{bb}x_{cc}x_{ab}x_{bc}x_{ca}x_{ad}^2.
\]
In sums over all triples of leaf degrees we take $b\leq c\leq d$. For $D$ take $b\leq c$. Both the centre and the attachment vertex have degree at least three. Counts with inadmissible degree labels are zero.

\begin{proposition}\label{prop:stars}
The moment polynomials $W_2,W_6,W_8,W_9$ determine all $\sigma_{a;bcd}$ and $\rho_{a;bc;d}$.
\end{proposition}
\begin{proof}
The ninth moment satisfies
\begin{equation}\label{eq:star-total}
W_9-B_9=18\sum_a\sum_{b\leq c\leq d}\sigma_{a;bcd}S_{a;bcd}
 +18\sum_a\sum_{b\leq c}\sum_d\rho_{a;bc;d}D_{a;bc;d}.
\end{equation}
For a star, each external edge is crossed twice. Three internal steps join the three distinct incidences at the centre in cyclic order. There are six projected walks starting at the centre and six starting at a leaf. The multiplier is $12\cdot9/6=18$. For $D$, the walk goes once around the triangle and uses the pendant edge twice. There are two directions around the triangle and five choices of first external step. The four changes each use one internal step, giving a factor of $10\cdot9/5=18$. Lemma~\ref{lem:support10} now gives Equation~\eqref{eq:star-total}.

\medskip\noindent\textit{Stars.}
Suppose first that none of the leaves has degree $a$. The only diagonal variable in $S_{a;bcd}$ is $x_{aa}$ and its exponent is three. A pendant triangle with at least two distinct degrees on its triangle produces at least two diagonal variables. If all three triangle degrees coincide, its diagonal exponent is at least seven. Therefore the star monomial identifies the centre degree and multiset of leaf degrees, with no collision from $D$. We obtain
\begin{equation}\label{eq:star-direct}
\sigma_{a;bcd}=\tfrac1{18}[S_{a;bcd}](W_9-B_9),
\qquad a\notin\{b,c,d\}.
\end{equation}

To allow leaves of degree $a$, extend a two-edge path at its middle vertex, choosing one of its $a-2$ further neighbours. With Kronecker delta $\delta_{ij}$, double counting gives
\begin{equation}\label{eq:star-extend}
(a-2)N_{a;bc}=\sum_d(1+\delta_{db}+\delta_{dc})\sigma_{a;bcd}.
\end{equation}
Here $d$ ranges over all degrees of $G$. The order of $b,c,d$ in $\sigma$ is immaterial. The coefficient counts possible choices of the added leaf of degree $d$ within a fixed star. First take $b,c\ne a$. The terms with $d\ne a$ are known by Equation~\eqref{eq:star-direct}, so the term $\sigma_{a;abc}$ is determined, even when $b=c$. Next take the pair $a,b$ with $b\ne a$. The only unknown is $\sigma_{a;aab}$ with coefficient two. Finally the pair $a,a$ gives $\sigma_{a;aaa}$ with coefficient three.

\medskip\noindent\textit{Pendant triangles.}
After subtracting the star terms from Equation~\eqref{eq:star-total}, each remaining monomial determines its four labels up to interchange of $b,c$. If there is only one diagonal variable, all three triangle vertices have that label and the pendant label is determined by the remaining factors. Otherwise $x_{aa}$ is the unique diagonal variable with a positive even exponent. Its exponent is $2+2(\delta_{ab}+\delta_{ac}+\delta_{ad})$. For $i\ne a$, the exponent of $x_{ii}$ is one if $i$ occurs once among $b,c$ and three if it occurs twice. These exponents recover $\{b,c\}$ with multiplicity, any unfilled position having label $a$. Dividing by $x_{aa}^2x_{bb}x_{cc}x_{ab}x_{bc}x_{ca}$ leaves $x_{ad}^2$ and determines $d$. Each desired count is therefore its remaining coefficient divided by eighteen.
\end{proof}

\subsection{Separating four-vertex paths from five-cycles}
\begin{proposition}\label{prop:five}
The moment polynomials $W_2,W_6,W_8,W_9,W_{10}$ determine all degree-labelled copies of $P_4$ and $C_5$.
\end{proposition}
\begin{proof}
Let $p_{abcd}=p_{dcba}$ count copies of $P_4$ with degrees $a,b,c,d$ in path order, and let $\Lcal_4$ be the corresponding set of patterns up to reversal. The weight of a shortest closed walk with this path as its external support is
\[
P_{abcd}=x_{bb}^2x_{cc}^2x_{ab}^2x_{bc}^2x_{cd}^2.
\]
For $\pi\in\Pcal_5$ put $c_\pi=c_5(G;\pi)$.

By Proposition~\ref{prop:stars} and \eqref{eq:known}, we can form the residual
\begin{equation}\label{eq:R10}
\mathcal R_{10}=W_{10}-B_{10}-U_{10}(K_{1,3})-U_{10}(D).
\end{equation}

By Lemma~\ref{lem:support10} only $P_4$ and $C_5$ remain. For a fixed $P_4$, the three external edges and two internal edges joining consecutive incidences form a path of length five in $T(G)$. A shortest closed walk goes from one end to the other and back. Its ten cyclic starting positions give ten rooted walks. The reverse is already one of these rotations. Thus each such path contributes $10P_{abcd}$. By Lemma~\ref{lem:lift}, each five-cycle contributes $20M_\pi$. We have shown
\begin{equation}\label{eq:mixture}
\mathcal R_{10}=10\sum_{\pi\in\Lcal_4}p_\pi P_\pi+
20\sum_{\pi\in\Pcal_5}c_\pi M_\pi.
\end{equation}

\medskip\noindent\textit{Reading the path pattern.}
For the path $abcd$, let $u_i$ be the number of occurrences of $i$ among the two internal vertices, and $v_i$ be its number among the two ends. The substitution used before Lemma~\ref{lem:injective} gives
\[
\left.P_{abcd}\right|_{x_{ij}=y_iy_j}=y_a^2y_b^8y_c^8y_d^2,
\qquad \lambda_i(P_{abcd})/2=4u_i+v_i.
\]
Since $0\leq v_i\leq2$, quotient and remainder on division by four determine $u_i,v_i$. Thus we know both multisets $\{b,c\}$ and $\{a,d\}$. Dividing $P_{abcd}$ by $x_{bb}^2x_{cc}^2x_{bc}^2$ leaves $x_{ab}^2x_{cd}^2$. The other pairing would produce $x_{ac}^2x_{bd}^2$. Equality requires $b=c$ or $a=d$, by comparing the factor $x_{ab}$ with the two factors on the other side. In either case the two pairings give the same path up to reversal. Hence different path patterns have different monomials.

\medskip\noindent\textit{The two common monomials.}
For each cycle monomial $M_\pi$, every $\lambda_i(M_\pi)$ is divisible by four. If $P_{abcd}=M_\pi$, then each $v_i$ is even, so both ends of the path have the same degree $a$. That degree occurs on the cycle, hence $x_{aa}$ divides $M_\pi$. In $P_{abca}$ this can happen only if at least one internal vertex has degree $a$. Up to reversal the path is therefore $aaaa$ or $aaba$ with $b\ne a$. Direct multiplication gives
\begin{equation}\label{eq:collisions}
P_{aaaa}=M_{aaaaa}=x_{aa}^{10},\qquad
P_{aaba}=M_{aabab}=x_{aa}^{4}x_{bb}^{2}x_{ab}^{4}\quad(a\ne b).
\end{equation}
Lemma~\ref{lem:injective} excludes any further cycle pattern for either monomial. For all other path patterns, Equation~\eqref{eq:mixture} gives $p_\pi=[P_\pi]\mathcal R_{10}/10$.

\medskip\noindent\textit{Extending paths of length two.}
Let $a\ne b$. There are $2N_{b;aa}$ ordered paths with degree sequence $(a,b,a)$. Extend each path at its first vertex. Excluding the middle vertex leaves $a-1$ choices. The extension fails to be a path only if the new vertex is the last vertex of the original path. Every triangle of pattern $aab$ gives two such failures. Each successful extension has degree sequence $(d,a,b,a)$. Exactly one orientation has this form, since $a\ne b$. Separating the $d=a$ term gives
\begin{equation}\label{eq:path-aaba}
p_{aaba}=2(a-1)N_{b;aa}-2t_{aab}-\sum_{d\ne a}p_{daba}.
\end{equation}
Now start with the $2N_{a;aa}$ ordered paths of pattern $(a,a,a)$. Each triangle of pattern $aaa$ gives six failures. A path of pattern $aaaa$ occurs in both orientations, whereas a path of pattern $daaa$ with $d\ne a$ occurs in only one. Consequently
\begin{equation}\label{eq:path-aaaa}
2p_{aaaa}=2(a-1)N_{a;aa}-6t_{aaa}-\sum_{d\ne a}p_{daaa}.
\end{equation}
All paths in both sums have ends of different degrees, so their counts are already known. Equations~\eqref{eq:path-aaba} and \eqref{eq:path-aaaa} determine the two missing path counts.

Finally, put $\widehat W_{10}=\mathcal R_{10}-10\sum_{\pi\in\Lcal_4}p_\pi P_\pi$. By Equation~\eqref{eq:mixture} and Lemma~\ref{lem:injective},
\[
\widehat W_{10}=20\sum_{\pi\in\Pcal_5}c_\pi M_\pi,
\qquad c_\pi=\tfrac1{20}[M_\pi]\widehat W_{10}.
\]
This recovers every five-cycle pattern, including both patterns in Equation~\eqref{eq:collisions}.
\end{proof}

\begin{proof}[Proof of Theorem~\ref{thm:main}]
Universally degree-weighted cospectral truncations have equal moment polynomials by Lemma~\ref{lem:moments}. Proposition~\ref{prop:joint}, Lemma~\ref{lem:paths2}, and Propositions~\ref{prop:triangles}, \ref{prop:four}, \ref{prop:stars} and \ref{prop:five} determine all the required counts from the five moments $W_2,W_6,W_8,W_9,W_{10}$.
\end{proof}

\begin{corollary}\label{cor:profiles}
For $a\in\{1,2,3\}$, the weighted spectra of $T(G)$ determine how many vertices of degree $a$ have each possible multiset of neighbour degrees.
\end{corollary}
\begin{proof}
For $a=1$, $e_{1b}$ gives the number of leaves with neighbour of degree $b$ if $b\ne1$, and $2e_{11}$ gives that number if $b=1$. For $a=2$, a vertex has exactly two neighbours, so $N_{2;bc}$ counts the vertices with full neighbour-degree profile $\{b,c\}$. For $a=3$ the full neighbour-degree profile $\{b,c,d\}$ is counted by $\sigma_{3;bcd}$.
\end{proof}

\section{Which cycle lengths are recoverable?}

For a cycle with distinct degrees, every edge between consecutive labels has a different weight variable. This forces any walk with the lift monomial to follow the cycle. Repeated labels can erase information about cyclic order. We first explain this distinction and then construct graphs for which even the total cycle count is lost.\label{sec:distinct}
\subsection{Cycles with distinct degree labels}

\begin{proof}[Proof of Theorem~\ref{thm:distinct}]
Let $\pi=(a_1,\ldots,a_k)$ have pairwise distinct labels, each at least two. We claim that
\begin{equation}\label{eq:distinct}
[M_\pi]W_{2k}=4k\,c_k(G;\pi).
\end{equation}

In a closed walk of weight $M_\pi$, each of the $k$ off-diagonal variables $x_{a_i a_{i+1}}$ occurs once. Each such factor represents a traversal of an external edge. The next step must be internal because the only available external edge would repeat the same variable. Thus the $k$ off-diagonal steps require at least $k$ internal steps. There are exactly $2k$ steps in total, and the remaining $k$ factors are all diagonal. Hence every remaining step is internal, with precisely one between successive external traversals.

Contracting the replacement cliques now gives a closed walk of length $k$ in $G$ whose unordered consecutive degree pairs are the edges of the cycle on the distinct labels $a_1,\ldots,a_k$. These pairs determine their cyclic order up to shift and reversal. Each degree occurs exactly once in the projected walk, so no original vertex can be repeated. The support is a simple $k$-cycle of pattern $\pi$. Conversely, such a cycle has the alternating lift of Lemma~\ref{lem:lift}, contributing $4k$ rooted walks of the required weight. This proves the formula.
\end{proof}

\begin{remark}\label{rem:six-cycle}
The first ambiguity in the lift monomial occurs at length six. Take two distinct labels $a,b\geq2$ and consider
\[
 \pi=(a,a,a,b,a,b),\qquad \pi'=(a,a,b,a,a,b).
\]
The two occurrences of $b$ are at distance two in $\pi$ and at distance three in $\pi'$. Yet both cycles have four vertices labelled $a$, two labelled $b$, two edges of type $aa$ and four of type $ab$. Thus
\[
 M_\pi=M_{\pi'}=(x_{aa}^4x_{bb}^2)(x_{aa}^2x_{ab}^4)
             =x_{aa}^6x_{bb}^2x_{ab}^4 .
\]
Together their alternating lifts contribute $24\bigl(c_6(G;\pi)+c_6(G;\pi')\bigr)$ to this coefficient of $W_{12}$.
\end{remark}

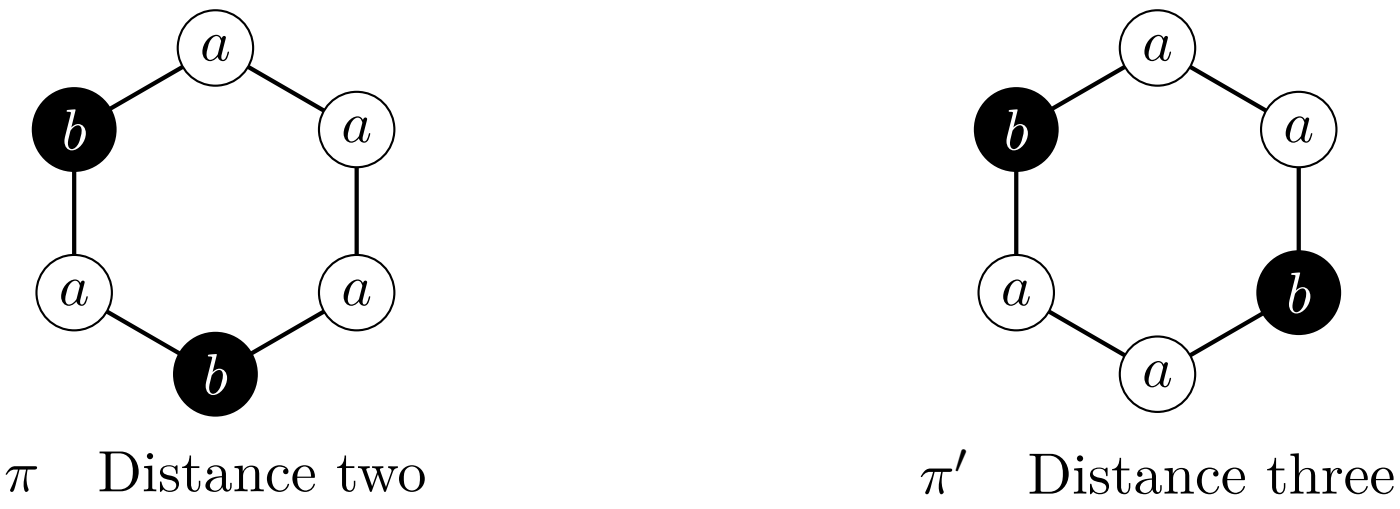
\begin{figure}[!htbp]
\centering
\begin{tikzpicture}[scale=.93,font=\small]
\foreach \j in {0,1}{
\begin{scope}[xshift={\j*6.7cm}]
\foreach \i in {0,...,5} {
  \coordinate (c\i) at ({1.16*cos(90-60*\i)},{1.16*sin(90-60*\i)});
}
\draw[thick] (c0)--(c1)--(c2)--(c3)--(c4)--(c5)--cycle;
\ifnum\j=0
 \foreach \i in {0,1,2,4} \node[circle,draw,fill=white,inner sep=2.4pt] at (c\i) {$a$};
 \foreach \i in {3,5} \node[circle,draw,fill=black,text=white,inner sep=2.4pt] at (c\i) {$b$};
 \node at (0,-1.85) {$\pi$\quad Distance two};
\else
 \foreach \i in {0,1,3,4} \node[circle,draw,fill=white,inner sep=2.4pt] at (c\i) {$a$};
 \foreach \i in {2,5} \node[circle,draw,fill=black,text=white,inner sep=2.4pt] at (c\i) {$b$};
 \node at (0,-1.85) {$\pi'$\quad Distance three};
\fi
\end{scope}}
\end{tikzpicture}
\caption{Two cyclic orders with the same lift monomial. The labels are degrees in the ambient graph.}
\label{fig:collision}
\end{figure}

A shared monomial alone does not settle whether the full spectra determine either count. We first construct a regular pair with different six-cycle counts. In Section~\ref{sec:irregular} we add one vertex to each graph and show that the two counts in Figure~\ref{fig:collision} both change under switching for $a=5$ and $b=4$.

\subsection{A six-cycle counterexample}\label{sec:six}

Dehghan and Banihashemi \cite{dehghan} used Godsil--McKay switching \cite{godsil-mckay} to study cycle counts in cospectral bipartite graphs. We use a regular switching pair as the starting point for all longer lengths.

\begin{proposition}\label{prop:six}
There are connected adjacency-cospectral $4$-regular graphs $G,H$ on twelve vertices with universally degree-weighted cospectral truncations and $c_6(G)=49$, $c_6(H)=46$.
\end{proposition}
\begin{proof}

Let $X=\{x_1,x_2,x_3,x_4\}$ be independent and let $Y=\{y_1,\ldots,y_8\}$ induce the cycle $y_1y_2\cdots y_8y_1$. Write $ij$ for $\{x_i,x_j\}$. In $G$ the sets $S_t=N_G(y_t)\cap X$, in cyclic order, are
\[
(S_1,\ldots,S_8)=(12,12,23,34,34,24,13,14).
\]
In $H$ replace each $S_t$ by $X\setminus S_t$ and keep the edges within $Y$. Each $x_i$ occurs in four sets, and each $y_t$ has two neighbours in each part. Both graphs are connected and $4$-regular.

With $X$ first, let $Q=\operatorname{diag}(\tfrac12J_4-I_4,I_8)$. Its first block maps each zero-one column of sum two to its complement. Since $Q$ is orthogonal and $X$ is independent, $A(H)=Q^\top A(G)Q$. Equation~\eqref{eq:regular} gives cospectral truncations. Both truncations are $4$-regular by \eqref{eq:degree}, so weighting multiplies each adjacency matrix by the same scalar $f(4,4)$.

Each six-cycle meets $X$ in one, two or three vertices, since $Y$ induces an eight-cycle and $X$ is independent. Below, $S_t$ refers to the graph being counted and indices on $Y$ are taken modulo eight.

\medskip\noindent\textit{One vertex in $X$.}
The vertices in $Y$ form a four-edge arc. Counting common neighbours of its endpoints gives
\[
\sum_{t=1}^8 |S_t\cap S_{t+4}|=0+1+1+1+0+1+1+1=6
\]
cycles in each graph. Opposite arcs have different edge sets.

\medskip\noindent\textit{Three vertices in $X$.}
The cycle alternates between $X$ and $Y$. For each triple in $X$, choose a common neighbour in $Y$ for each pair. The choices are distinct since $|S_t|=2$. In either graph only $12$ and $34$ occur twice, and all other pairs occur once. Each triple contains one doubled pair, giving $2\binom43=8$ cycles.

\medskip\noindent\textit{Two vertices in $X$.}
Fix $x_i,x_j$ with $i<j$. The two paths between them have lengths $2,4$ or $3,3$ and disjoint interiors in $Y$. To list the possible interiors of a path of length $\ell$, take $\ell-1$ consecutive vertices of $Y$ in either direction, starting at a neighbour of $x_i$ and ending at a neighbour of $x_j$. Count a singleton only once. For lengths $2,4$ pair each singleton with each disjoint triple. For lengths $3,3$ count unordered pairs of disjoint ordered pairs. The resulting counts are
\[
\begin{array}{lrrrrrr|r}
\toprule
\text{Graph and lengths}&12&13&14&23&24&34&\text{Total}\\
\midrule
G\ (2,4)&3&2&2&2&3&1&13\\
G\ (3,3)&5&1&1&4&3&8&22\\
H\ (2,4)&3&2&1&2&3&1&12\\
H\ (3,3)&4&1&2&3&2&8&20\\
\bottomrule
\end{array}
\]
For $x_1,x_2$ in $G$, for instance, the singleton indices are $1,2$ and the triples are $123,781,812,876$, giving three disjoint choices. The ordered pairs are $12,23,21,76,81$, giving five disjoint choices. Here the digits denote indices in $Y$.

Adding the three cases gives
\[
 c_6(G)=6+8+13+22=49,\qquad c_6(H)=6+8+12+20=46.
\]
Every cycle counted here has pattern $(4,4,4,4,4,4)$.
\end{proof}

\subsection{Two nonconstant six-cycle patterns}\label{sec:irregular}

In a regular graph, varying $f$ only rescales the adjacency matrix of the truncation. To see what happens when the weights vary independently, add a vertex $z$ adjacent to all of $Y$ and to none of $X$ in each graph of Proposition~\ref{prop:six}. Write $G^+$ and $H^+$ for the resulting graphs. The degrees on $X$, $Y$ and $\{z\}$ are now $4$, $5$ and $8$, respectively. In particular, the degree pattern of a cycle avoiding $z$ records exactly where it meets $X$.

We first give a sufficient condition for a similarity to survive truncation. For a graph $F$, let $D(F)$ be its degree matrix and let $L_b(F)$ be the diagonal matrix whose entry at $v$ is the number of neighbours of $v$ of degree $b$.

\begin{lemma}\label{lem:profiles}
Suppose that an invertible matrix $Q$ satisfies
\[
 A(F)Q=QA(F'),\quad D(F)Q=QD(F'),\quad
 L_b(F)Q=QL_b(F')\ \text{for every }b.
\]
Then $T(F)$ and $T(F')$ are universally degree-weighted cospectral.
\end{lemma}
\begin{proof}
Fix $f$ and put $s_a=f(a,a)$. Let $U$ have one column per vertex $v$ of $F$, equal to $\sqrt{s_{d(v)}}$ times the indicator vector of its replacement clique. Subtracting $UU^\top$ from $\af(T(F))$ removes the off-diagonal entries within each clique. The resulting matrix $R$ is a direct sum of blocks, one for each edge with endpoint degrees $a,b$,
\[
 R_{ab}=\begin{pmatrix}-s_a&f(a,b)\\ f(a,b)&-s_b\end{pmatrix},
 \qquad h_{ab}=(t+s_a)(t+s_b)-f(a,b)^2.
\]
The matrix determinant lemma over $\mathbb R(t)$ gives
\begin{equation}\label{eq:reduction}
 \det(tI-\af(T(F)))=
 \left(\prod_{a\leq b} h_{ab}^{e_{ab}}\right)\det(I-K_F),
 \qquad K_F=U^\top(tI-R)^{-1}U.
\end{equation}
Write $E_a$ for the diagonal projection onto the vertices of degree $a$. Inverting the two-by-two blocks gives
\[
 K_F=\sum_{a,b}\frac{s_a(t+s_b)}{h_{ab}} E_a L_b(F)
   +\sum_{a,b}\frac{\sqrt{s_as_b}\, f(a,b)}{h_{ab}} E_a A(F) E_b .
\]
The first sum records the diagonal entries. The second records both orientations of each edge. The relation for $D$ intertwines the degree projections, since each is a polynomial in $D$ by interpolation. The hypotheses therefore give $K_F Q=Q K_{F'}$. They also give equal edge counts $e_{ab}$, since $\tr(E_aL_b(F))$ counts each $ab$-edge once for $a\ne b$ and twice for $a=b$. The two factors in \eqref{eq:reduction} agree for $F$ and $F'$, proving equality of their characteristic polynomials.
\end{proof}

The first two relations in Lemma~\ref{lem:profiles} define \emph{degree similarity} in the sense of Godsil and Sun \cite{godsil}. They already imply that $Q$ intertwines $\af(F)$ and $\af(F')$ for every $f$, since $Q$ respects degree classes \cite{fan}. Formula~\eqref{eq:reduction} explains why the lemma also considers $L_b$. The diagonal entries of $K_F$ depend on the degrees of the neighbours of each vertex.

For example, suppose that in both graphs every vertex of degree $a$ has exactly $m_{ab}$ neighbours of degree $b$, with the same numbers $m_{ab}$ in the two graphs. Then $L_b=\sum_a m_{ab}E_a$, so the third relation follows from the second. Our thirteen-vertex graphs have this property. In Section~\ref{sec:eleven} we give a degree-similar pair whose truncations can be distinguished.

\begin{proposition}\label{prop:irregular}
The connected irregular graphs $G^+,H^+$ on thirteen vertices have universally degree-weighted cospectral complete truncations. Their six-cycle counts satisfy
\[
\begin{array}{lrr}
\toprule
\text{Cyclic degree pattern} & G^+ & H^+\\
\midrule
(5,5,5,4,5,4)&13&12\\
(5,5,4,5,5,4)&22&20\\
\text{All patterns combined}&251&248\\
\bottomrule
\end{array}
\]
\end{proposition}
\begin{proof}
With the vertices ordered as $X,Y,z$, put $Q=\operatorname{diag}(\tfrac12J_4-I_4,I_8,1)$. As in Proposition~\ref{prop:six}, this matrix implements the switch on the $X,Y$ block. The edges at $z$ are unchanged. In either graph, each vertex of $X$ has four neighbours of degree five. Each vertex of $Y$ has two neighbours of degree four, two of degree five and one of degree eight. All eight neighbours of $z$ have degree five. Thus $D$ and each $L_b$ agree for the two graphs and are scalar on $X$. Lemma~\ref{lem:profiles} applies.

The two displayed patterns avoid $z$ and meet $X$ twice. The distances between the two vertices in $X$ along the two arcs are $2,4$ and $3,3$, respectively. The two rows of counts therefore follow directly from the path counts in Proposition~\ref{prop:six}.

It remains to count the six-cycles through $z$. Removing $z$ gives a path of length four with both ends in $Y$, counted up to reversal. Put $q_i=\sum_{t=1}^8 |S_t\cap S_{t+i}|$, with indices modulo eight. The list in Proposition~\ref{prop:six} gives $q_1=9$ and $q_2=7$. Complementing two-element subsets of $X$ preserves their intersection size.
\begin{itemize}
\setlength{\itemsep}{3pt}
\item[$\bullet$] There are eight paths entirely in the eight-cycle on $Y$.
\item[$\bullet$] For a path of type $YXYYY$, orient it with $X$ second. Write it as $y_s x_i y_t y_{t+\varepsilon} y_{t+2\varepsilon}$, where $\varepsilon=\pm1$. Choose $y_t$, then $x_i$, then $y_s\ne y_t$ adjacent to $x_i$, and finally the direction $\varepsilon$. This gives $8\cdot2\cdot3\cdot2$ choices. For $j=1,2$, the forbidden equality $y_s=y_{t+j\varepsilon}$ occurs $2q_j$ times, since $x_i$ must be a common neighbour of $y_t$ and $y_{t+j\varepsilon}$ in $X$. This leaves $96-2q_1-2q_2=64$ paths.
\item[$\bullet$] For type $YYXYY$, choose the middle vertex in $X$ and an unordered pair of its neighbours. Extending both ends along the eight-cycle gives four choices. An adjacent pair loses three choices, and a pair at distance two loses one. This gives $4\binom42\cdot4-3q_1-q_2=62$ paths.
\item[$\bullet$] For type $YXYXY$, fix $x_i,x_j$ with $i<j$ in that order. If they have $m$ common neighbours, the middle vertex has $m$ choices. Of the $3^2$ choices for the ends, $m-1$ coincide. Two pairs have $m=2$ and four have $m=1$, giving $2\cdot 2\cdot8+4\cdot9=68$ paths.
\end{itemize}
Both graphs gain $8+64+62+68=202$ six-cycles. Adding these to the original counts $49$ and $46$ proves the last row.
\end{proof}

Thus neither of the two pattern counts in Figure~\ref{fig:collision} is determined in general, even by the full family of weighted spectra.

\subsection{Adding a path alongside each edge}\label{sec:parallel}

For an integer $\ell\geq2$, let $F^{(\ell)}$ be obtained from a simple graph $F$ by retaining every edge $uv$ and adding a path of length $\ell$ from $u$ to $v$. All internal vertices of the added paths are new and distinct. Each edge on a cycle now offers two routes. Taking the longer route just once turns a six-cycle into a cycle of length $6+(\ell-1)$.

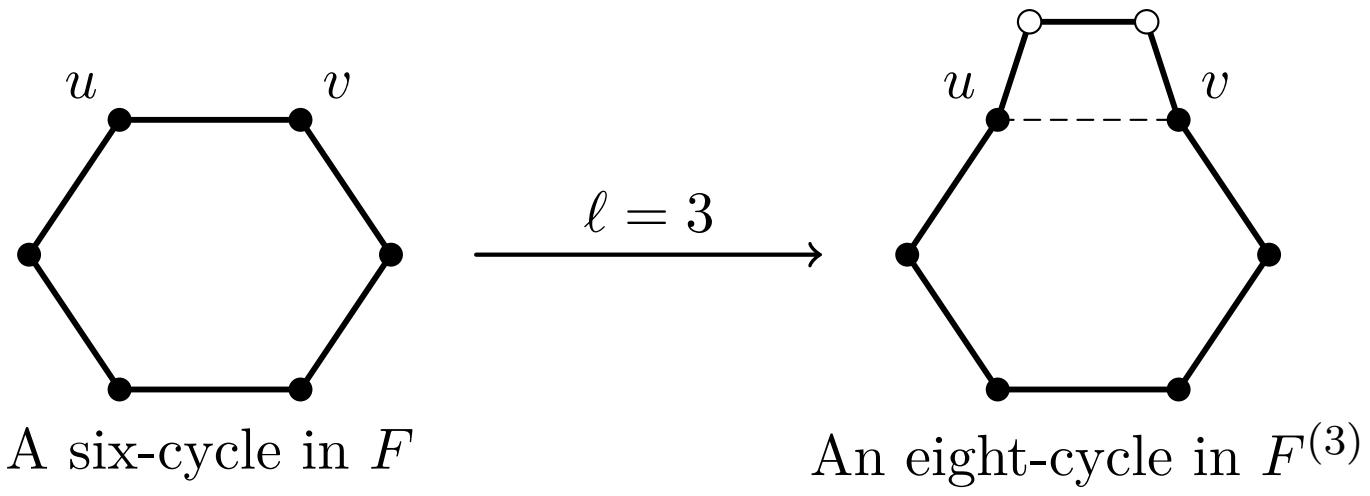
\begin{figure}[!htbp]
\centering
\begin{tikzpicture}[scale=.88, line cap=round,line join=round,font=\small]
\foreach \k in {0,1}{
\begin{scope}[xshift={\k*6.6cm}]
\foreach \i in {0,...,5}{
\coordinate (v\i) at ({1.36*cos(120-60*\i)},{1.17*sin(120-60*\i)});
}
\draw[line width=1.1pt] (v1)--(v2)--(v3)--(v4)--(v5)--(v0);
\ifnum\k=0
\draw[line width=1.1pt] (v0)--(v1);
\else
\draw[densely dashed] (v0)--(v1);
\draw[line width=1.1pt] (v0)--(-.44,1.75)--(.44,1.75)--(v1);
\foreach \x in {-.44,.44} \draw[fill=white] (\x,1.75) circle (2.5pt);
\fi
\foreach \i in {0,...,5}\node[vertex] at (v\i) {};
\node[above left] at (v0) {$u$};
\node[above right] at (v1) {$v$};
\ifnum\k=0
\node at (0,-1.5) {A six-cycle in $F$};
\else
\node at (0,-1.5) {An eight-cycle in $F^{(3)}$};
\fi
\end{scope}}
\draw[->,thick] (2.0,0)--(4.6,0) node[midway,above] {$\ell=3$};
\end{tikzpicture}
\caption{The eight-cycle takes the new path from $u$ to $v$ and the other five edges of the six-cycle. The dashed edge $uv$ remains available. The added paths along the other edges are omitted.}
\label{fig:parallel}
\end{figure}

If $F$ is $r$-regular, its original vertices now have degree $2r$ and the new vertices have degree two. Thus \eqref{eq:regular} no longer applies directly when $r\geq2$. The following lemma explains why the weighted spectra still agree.

\begin{lemma}\label{lem:parallel}
Let $F$ and $F'$ be adjacency-cospectral $r$-regular graphs, $r\geq2$. For each $\ell\geq2$, the complete truncations of $F^{(\ell)}$ and $(F')^{(\ell)}$ are universally degree-weighted cospectral.
\end{lemma}
\begin{proof}
Fix $f$ and write $n=|V(F)|$, $m=|E(F)|$, $a=f(2r,2r)$ and $A=\af(T(F^{(\ell)}))$. For each original vertex $v$, let $b_v$ be the indicator vector of its replacement clique. Let $B$ have columns $b_v$, and put
\[
D_0=A-aBB^\top.
\]
On each original clique the subtraction replaces $a(J-I)$ by $-aI$. This separates the incidences belonging to different original edges. The cliques of order two at the new vertices are unchanged.

After reordering the incidences, $D_0$ is therefore a direct sum of $m$ identical blocks $D_*$. The block for $uv$ contains the two incidences of $uv$ and the $2\ell$ incidences of the added path. The external edges and the internal edges at new vertices stay in this block. Reversing the two routes interchanges $u$ and $v$ and preserves all weights.

Work over the rational functions in $t$ and set $R=(tI-D_*)^{-1}$. In one block let $p,q$ be the restrictions of $b_u,b_v$, respectively. Each has two nonzero entries. By reversal symmetry,
\[
p^\top Rp=q^\top Rq=:\alpha(t),\qquad
p^\top Rq=q^\top Rp=:\beta(t).
\]
Each vertex meets $r$ blocks. Two distinct vertices share a block precisely when they are adjacent in $F$, and then share just one. Hence
\[
 B^\top(tI-D_0)^{-1}B=r\alpha(t)I_n+\beta(t)A(F).
\]
The matrix determinant lemma now gives
\begin{equation}\label{eq:parallel-det}
\begin{aligned}
\det(tI-A)
 &=\det(tI-D_0)\det\!\left(I_n-aB^\top(tI-D_0)^{-1}B\right)\\
 &=\det(tI-D_*)^m
 \prod_{\lambda\in\spec A(F)}\bigl(1-ar\alpha(t)-a\beta(t)\lambda\bigr).
\end{aligned}
\end{equation}
The product counts eigenvalues with multiplicity. The block $D_*$ depends only on $r,\ell,f$. The right-hand side is therefore the same for $F$ and $F'$. Equality in $\mathbb R(t)$ gives equality of the two characteristic polynomials, including at the zeros of $\det(tI-D_*)$. This proves the lemma for every $f$.
\end{proof}

\subsection{Counting the longer cycles}\label{sec:all-lengths}

Let $C_F(z)=\sum_{j\geq3}c_j(F)z^j$ record the numbers of simple cycles in $F$. The two routes in Figure~\ref{fig:parallel} give a substitution rule.

\begin{lemma}\label{lem:substitution}
For every simple graph $F$ with $m$ edges and every $\ell\geq2$,
\begin{equation}\label{eq:substitution}
 C_{F^{(\ell)}}(z)=m z^{\ell+1}+C_F(z+z^\ell).
\end{equation}
\end{lemma}
\begin{proof}
A cycle that enters an added path must follow it to the other end, since its internal vertices have degree two. If the cycle also uses the original edge joining those ends, it consists of just these two routes. This gives one cycle of length $\ell+1$ per edge.

Every other cycle projects to a simple cycle in $F$ by replacing each added path it uses by the corresponding edge. Indeed, its original vertices are distinct and it uses at most one route for each edge. Conversely, for each edge of a given $j$-cycle, choose independently between the edge and the added path. The resulting cycles are distinct as edge sets, and their lengths are recorded by $(z+z^\ell)^j$.
\end{proof}

\begin{proof}[Proof of Theorem~\ref{thm:classification}]
Theorem~\ref{thm:main} gives $(3)\Rightarrow(1)$. Summing over degree patterns gives $(1)\Rightarrow(2)$. To prove $(2)\Rightarrow(3)$, take the connected graphs $G,H$ of Proposition~\ref{prop:six} and set
\[
 \Delta_j=c_j(G)-c_j(H).
\]
We have $\Delta_3=\Delta_4=\Delta_5=0$ by Theorem~\ref{thm:main}, and $\Delta_6=3$ by construction. This settles $k=6$.

Fix $k\geq7$ and put $\ell=k-5$. Lemma~\ref{lem:parallel} gives universally degree-weighted cospectral truncations for $G^{(\ell)}$ and $H^{(\ell)}$. Both graphs are connected. Since $G$ and $H$ have the same number of edges, the first term in \eqref{eq:substitution} cancels. Therefore
\begin{equation}\label{eq:gap}
\begin{aligned}
 c_k(G^{(\ell)})-c_k(H^{(\ell)})
 &=[z^k]\sum_{j\geq3}\Delta_j(z+z^\ell)^j\\
 &=\Delta_k+6\Delta_6=\Delta_k+18.
\end{aligned}
\end{equation}
Indeed, choosing $h$ added paths gives length $j+h(k-6)$. For length $k$, the choices $h=0$ and $h=1$ require $j=k$ and $j=6$, respectively. The latter offers six choices of edge. For $h\geq2$ we have $j\leq12-k\leq5$, where all differences vanish.

If $\Delta_k\ne0$, the original pair already distinguishes the two $k$-cycle counts. If $\Delta_k=0$, the enlarged pair has counts differing by $18$. Thus for each $k\geq6$ there is a connected counterexample.
\end{proof}

The construction also identifies a particular degree pattern that fails at every length $k\geq7$. In the enlarged graphs, a cycle with exactly six original vertices and $k-6$ new vertices uses just one added path. Conversely, each six-cycle gives six such cycles. For $\ell=k-5$ and
\[
 \pi_k=(\underbrace{8,\ldots,8}_{6},\underbrace{2,\ldots,2}_{k-6}),
\]
we obtain
\begin{equation}\label{eq:pattern-gap}
 c_k(G^{(\ell)};\pi_k)-c_k(H^{(\ell)};\pi_k)=6(49-46)=18.
\end{equation}
For example, the eight-cycle in Figure~\ref{fig:parallel} illustrates the choice of one longer route. Applied to our pair with $\ell=3$, this gives $294$ and $276$ cycles of pattern $(8,8,8,8,8,8,2,2)$, irrespective of the eight-cycles already in $G$ and $H$.

\section{Counterexamples and limits of spectral determination}\label{sec:examples}

Theorem~\ref{thm:main} gives all the positive cases of Theorem~\ref{thm:small}. The two remaining graphs, $K_4-e$ and $K_4$, can both be viewed as two triangles sharing an edge, with the two opposite vertices also joined in $K_4$. We treat them separately because copies need not be induced.

\subsection{Diamonds in the twelve-vertex pair}

\begin{proposition}\label{prop:diamond}
The graphs $G,H$ of Proposition~\ref{prop:six} contain seven and six copies of the diamond $K_4-e$, respectively.
\end{proposition}
\begin{proof}
In a diamond the two vertices of degree three determine a unique edge. Choosing that edge and two common neighbours of its endpoints gives
\begin{equation}\label{eq:diamonds}
 N_{K_4-e}(F)=\sum_{uv\in E(F)}\binom{|N_F(u)\cap N_F(v)|}{2}.
\end{equation}
If the two common neighbours are adjacent, we omit their edge. In particular, a copy of $K_4$ contributes six diamonds.

For an edge $y_ty_{t+1}$ the common neighbours are exactly $S_t\cap S_{t+1}$. This intersection has size two precisely for $t=1,4$ in both graphs. For $x_i y_t$ the only possible common neighbours are $y_{t-1}$ and $y_{t+1}$. Both are present exactly when $x_i\in S_{t-1}\cap S_t\cap S_{t+1}$. Reading the cyclic list in Proposition~\ref{prop:six} and its complements gives
\[
\begin{array}{c|rrrrrrrr|r}
t&1&2&3&4&5&6&7&8&\text{Sum}\\
\midrule
G &1&1&0&1&1&0&0&1&5\\
H &1&1&0&1&1&0&0&0&4
\end{array}
\]
where each entry is the size of the triple intersection. Equation~\eqref{eq:diamonds} now gives $2+5=7$ and $2+4=6$.
\end{proof}

\subsection{Four-cliques in the rook and Shrikhande graphs}

\begin{proposition}\label{prop:rook}
Let $R=K_4\square K_4$ be the $4$-by-$4$ rook graph and let $S$ be the Shrikhande graph. Then $R$ and $S$ are non-isomorphic $6$-regular graphs with universally degree-weighted cospectral, non-isomorphic complete truncations. Nevertheless, $R$ contains eight copies of $K_4$ and $S$ contains none.
\end{proposition}
\begin{proof}
The rook graph has vertex set $\mathbb Z_4\times\mathbb Z_4$, where distinct vertices are adjacent if they agree in one coordinate. It has $16$ vertices, is $6$-regular, and every pair of distinct vertices has exactly two common neighbours: if they are adjacent these are the other vertices in their common row or column, and otherwise they are the two remaining corners of the rectangle they determine.

In the Shrikhande graph on the same vertex set, two vertices are adjacent if their difference lies in
\[
\mathcal B=\{\pm(1,0),\ \pm(0,1),\ \pm(1,1)\}
\subseteq\mathbb Z_4^2.
\]
It is $6$-regular. Each nonzero element of $\mathbb Z_4^2$ occurs twice as an ordered difference of distinct elements of $\mathcal B$ (as is checked directly from its six elements). Thus any two distinct vertices have two common neighbours. Both graphs are connected and strongly regular with parameters $(16,6,2,2)$. For either adjacency matrix $A$, the common-neighbour property gives
\[
A^2=4I+2J.
\]
On the orthogonal complement of the constant vector, all adjacency eigenvalues belong to $\{2,-2\}$. Their multiplicities follow from the order and zero trace, giving
\[
\spec A(R)=\spec A(S)=\{6^{(1)},2^{(6)},(-2)^{(9)}\}.
\]

In the rook graph the four rows and four columns induce eight copies of $K_4$, and these are the only ones because any clique of size at least three must lie in a single row or column. In the Shrikhande graph, the neighbours of $(0,0)$ induce a six-cycle, in order
\[
(1,0),\ (1,1),\ (0,1),\ (-1,0),\ (-1,-1),\ (0,-1).
\]
This cycle has no triangle. Translation is an automorphism, so every vertex has triangle-free neighbourhood, excluding a copy of $K_4$. The different $K_4$ counts prove $R\not\cong S$.
Equation~\eqref{eq:regular} gives cospectral truncations. Both are $6$-regular, so their weighted spectra agree for every $f$.

No external edge belongs to a triangle, since external edges form a matching between distinct replacement cliques. The maximal cliques of order six in either truncation are therefore precisely the replacement cliques. Contracting them recovers the original graph, so an isomorphism of the truncations would imply $R\cong S$.
\end{proof}

\begin{proof}[Proof of Theorem~\ref{thm:small}]
Summing over degree assignments gives $(1)\Rightarrow(2)$. If $|E(F)|\leq |V(F)|$, the possibilities are
\[
 K_1,\ K_2,\ P_3,\ P_4,\ K_{1,3},\ C_3,\ C_4,\ D.
\]
The joint degree data give the labelled counts for $K_1$ and $K_2$. Theorem~\ref{thm:main} and Lemma~\ref{lem:moments} give the remaining counts, proving $(3)\Rightarrow(1)$. A simple graph on at most four vertices with more edges than vertices must be $K_4-e$ or $K_4$. Propositions~\ref{prop:diamond} and~\ref{prop:rook} exclude these two graphs even for connected hosts. This proves $(2)\Rightarrow(3)$.
\end{proof}

\subsection{When degree similarity is insufficient}\label{sec:eleven}
In Proposition~\ref{prop:irregular}, every vertex in the switching set has four neighbours of degree five. What if the vertices in that set have the same degree but different neighbour-degree profiles? The following example shows how labelled stars can then distinguish the truncations.

\begin{proposition}\label{prop:eleven}
There are connected degree-similar graphs $G,H$ on eleven vertices and fifteen edges such that $T(G)$ and $T(H)$ are not universally degree-weighted cospectral.
\end{proposition}
\begin{proof}
Let
\[
X=\{x_1,x_2,x_3,x_4\},\qquad
Y=\{y_{ij}:1\leq i<j\leq4\},
\]
and add a vertex $z$. In $G$, join $y_{ij}$ to $x_i,x_j$. In $H$, join $y_{ij}$ to the other two vertices of $X$. In both graphs join $z$ to $y_{12},y_{13},y_{23}$ and add no other edges. In each graph of Figure~\ref{fig:switching}, $X\cup Y$ induces the one-subdivision of $K_4$. Both graphs are connected and bipartite. The vertices in $X\cup\{z\}$ and the three neighbours of $z$ have degree three. The other vertices have degree two.

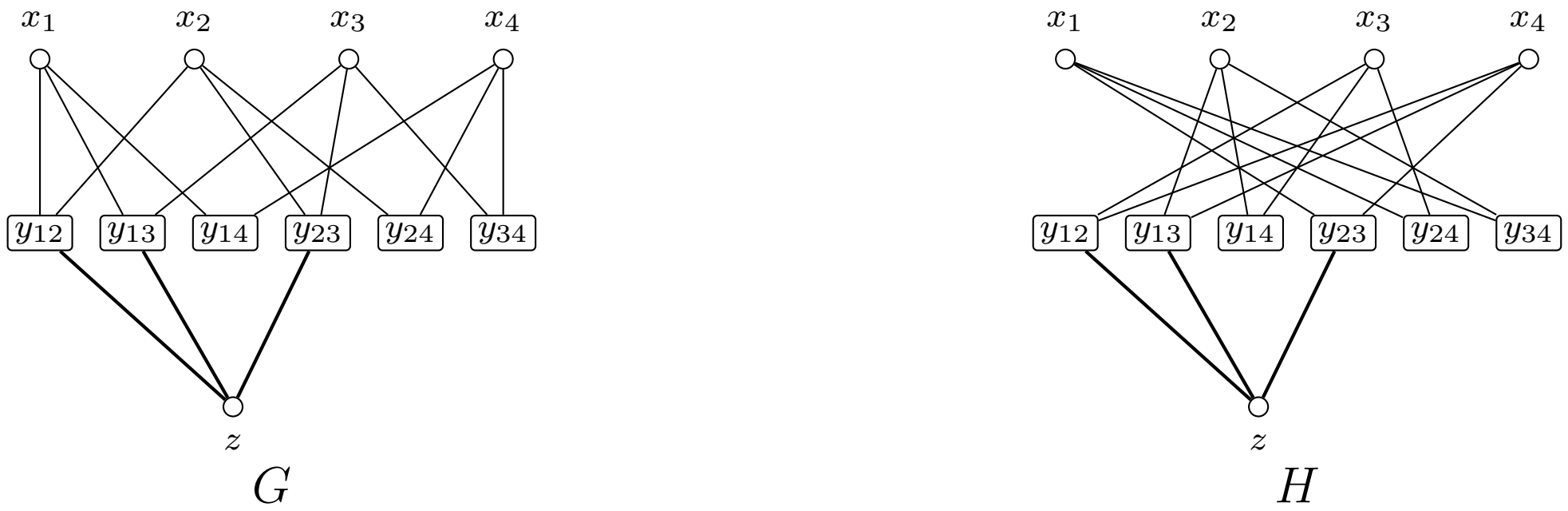
\begin{figure}[htbp]
\centering
\begin{tikzpicture}[x=0.64cm,y=0.72cm,
  v/.style={circle,draw=black,fill=white,inner sep=1.6pt,font=\scriptsize},
  t/.style={font=\scriptsize}]
\foreach \t in {0,1} {
 \begin{scope}[xshift={\t*8.5cm}]
  \foreach \i in {1,...,4} {
   \node[v,label={[t]above:$x_{\i}$}] (x\i) at ({2*\i-2},2.0) {};
  }
  \foreach \pair [count=\p] in {12,13,14,23,24,34} {
   \node[draw,rounded corners=1pt,inner sep=1.6pt,fill=white,font=\scriptsize] (y\pair) at ({1.2*\p-1.2},0) {$y_{\pair}$};
  }
  \node[v,label={[t]below:$z$}] (z) at (2.5,-2) {};
  \foreach \i/\j/\pair in {1/2/12,1/3/13,1/4/14,2/3/23,2/4/24,3/4/34} {
   \ifnum\t=0
    \draw (x\i)--(y\pair)--(x\j);
   \else
    \foreach \k in {1,...,4} {
     \ifnum\k=\i\relax\else\ifnum\k=\j\relax\else
      \draw (x\k)--(y\pair);
     \fi\fi
    }
   \fi
  }
  \draw[thick] (z)--(y12) (z)--(y13) (z)--(y23);
  \ifnum\t=0
   \node at (3,-2.9) {$G$};
  \else
   \node at (3,-2.9) {$H$};
  \fi
 \end{scope}
}
\end{tikzpicture}
\caption{The eleven-vertex pair. Switching complements each two-element neighbourhood in $X$ of a vertex of $Y$, while the three edges incident with $z$ are unchanged.}
\label{fig:switching}
\end{figure}
Order $X$ first and set $Q=\operatorname{diag}(\tfrac12J_4-I_4,I_7)$. The block from $X$ to $Y$ has columns $f(3,d(y_{ij}))(\mathbf e_i+\mathbf e_j)$ in $G$. As in Proposition~\ref{prop:six}, the first block of $Q$ complements each pair and preserves the scalar weight. All other edges are unchanged. Thus
\begin{equation}\label{eq:switch-similarity}
A_f(H)=Q^\top A_f(G)Q
\end{equation}
for every $f$. The matrix $Q$ also commutes with the common degree matrix.

In $G$, the vertex $x_4$ has three neighbours of degree two. No vertex of degree three in $H$ has this property. Table~\ref{tab:switch-stars} gives the full counts.

\begin{table}[!htbp]
\centering
\caption{Labelled copies of $K_{1,3}$ in the eleven-vertex pair.}
\label{tab:switch-stars}
\begin{tabular}{lrr}
\toprule
Centre and leaf degree pattern & $G$ & $H$\\
\midrule
$3;2,2,2$ & 1 & 0\\
$3;2,2,3$ & 0 & 3\\
$3;2,3,3$ & 3 & 0\\
$3;3,3,3$ & 4 & 5\\
\bottomrule
\end{tabular}
\end{table}

Thus $\sigma_{3;222}(G)=1$ and $\sigma_{3;222}(H)=0$. This proves non-isomorphism, and Proposition~\ref{prop:stars} distinguishes the weighted spectra of the truncations.
\end{proof}

We can also exhibit a weight function that separates the two truncations. Write $s=f(3,3)$, $r=f(2,3)$ and $u=f(2,2)$. In both graphs the only nonzero edge counts are $e_{33}=9$ and $e_{23}=6$. Table~\ref{tab:switch-stars} and the three vertices of degree two give the same nonzero two-edge path counts in both graphs,
\[
N_{3;33}=15,\quad N_{3;23}=6,\quad N_{3;22}=3,\quad N_{2;33}=3.
\]
Both graphs are triangle-free. Each four-cycle contains $z$, since the subdivision of $K_4$ has girth six. Each pair of neighbours of $z$ has exactly one common neighbour in $X$, giving three four-cycles of pattern $(3,3,3,3)$. Hence $B_9$ agrees for the two graphs. Only the stars contribute to the difference in \eqref{eq:star-total}, giving
\begin{align}
W_9(G;f)-W_9(H;f)
&=18s^3\bigl(r^6-3s^2r^4+3s^4r^2-s^6\bigr)\notag\\
&=-18s^3(s^2-r^2)^3.\label{eq:W9diff}
\end{align}
In particular, $s=2$, $r=u=1$ gives $W_9(G;f)-W_9(H;f)=-3888$.

\section{Summary and further questions}\label{sec:conclusion}

Table~\ref{tab:summary} gives sufficient moment orders for each recovery result. Each order refers to an entire polynomial in the degree-pair weights. We make no claim that these orders are minimal.

\begin{table}[!htbp]
\centering
\caption{Recovery from the weighted spectra of $T(G)$.}
\label{tab:summary}
\begin{tabular}{@{}ll@{}}
\toprule
Statistic in $G$ & Sufficient orders\\
\midrule
Joint degree data & $2$\\
Degree-labelled $P_3$ and $C_3$ & $2,6$\\
Degree-labelled $C_4$ & $2,6,8$\\
Degree-labelled $K_{1,3}$ and $D$ & $2,6,8,9$\\
Neighbour-degree profiles for degrees $1,2,3$ & $2,6,8,9$\\
Degree-labelled $P_4$ and $C_5$ & $2,6,8,9,10$\\
$C_k$ with pairwise distinct degrees & $2k$\\
\midrule
Total number of $k$-cycles, each fixed $k\geq6$ & All orders insufficient\\
Either six-cycle pattern in Proposition~\ref{prop:irregular} & All orders insufficient\\
Number of copies of $K_4-e$ or $K_4$ & All orders insufficient\\
\bottomrule
\end{tabular}
\end{table}

Theorems~\ref{thm:classification} and~\ref{thm:small} answer Problem~\ref{prob:main} for cycles and for connected graphs on at most four vertices. The bound on the order of $F$ matters. A cycle of length six is already a unicyclic graph whose count is not determined. Which trees and unicyclic graphs on five vertices admit recovery for every degree assignment?

For every $k\geq6$ some nonconstant degree pattern fails to be recoverable, by Proposition~\ref{prop:irregular} and \eqref{eq:pattern-gap}. Theorem~\ref{thm:distinct} covers patterns with pairwise distinct degrees. What happens if exactly one degree occurs twice and all others occur once?

For vertices of degree four, Theorem~\ref{thm:main} gives the aggregate counts of triples of neighbour degrees. Do the spectra also determine the distribution of the full four-element multisets?

Lemma~\ref{lem:profiles} gives a sufficient condition for degree-similar graphs to have universally degree-weighted cospectral truncations. Proposition~\ref{prop:eleven} shows that degree similarity alone does not suffice. Can one characterise the pairs for which cospectrality is preserved?

\section*{Acknowledgements}

This work was supported by the National Natural Science Foundation
of China (Grant Nos. 12361072 and 12526315), the Xinjiang Talent
Development Fund (Grant No. XJRC-2025-KJ-PY-KJLJ-107), and the
Xinjiang Uygur Autonomous Region Natural Science Foundation
(Grant No. 2025D01D13).

\section*{Declaration of generative AI and AI-assisted technologies in the manuscript preparation process}
We used ChatGPT (OpenAI) to help find the twelve-vertex pair in Proposition~\ref{prop:six} by computational search, check subgraph counts, formulate the small-subgraph classification and edit the manuscript. Sections~\ref{sec:distinct} and~\ref{sec:examples} give self-contained proofs of the results.

\setlength{\bibsep}{4pt}

\end{document}